\documentclass[11pt]{amsart}
\usepackage{fullpage}
\usepackage{amssymb}
\usepackage{bm} 
\usepackage{colonequals}
\usepackage{mathtools}
\usepackage[bookmarks,colorlinks,breaklinks]{hyperref}  
\usepackage[top=2cm, bottom=4.5cm, left=3cm, right=3cm]{geometry}
\hypersetup{linkcolor=blue,citecolor=blue,filecolor=blue,urlcolor=blue} 
\newtheorem{theorem}{Theorem}
\newtheorem{proposition}[theorem]{Proposition}
\newtheorem{lemma}[theorem]{Lemma}
\newtheorem{claim}[theorem]{Claim}
\theoremstyle{remark}
\newtheorem{remark}[theorem]{Remark}

\newcommand{\F}{\mathbb F}
\newcommand{\PP}{\mathbb P}
\newcommand{\Tr}{\operatorname{Tr}}
\newcommand{\N}{\operatorname{N}}
\newcommand{\ev}{\operatorname{ev}}
\allowdisplaybreaks
\makeatletter
\@namedef{subjclassname@2020}{\textup{2020} Mathematics Subject Classification}
\makeatother

\begin{document}

\title{Geometric irreducibility in linear families of hypersurfaces over finite fields}

\author{Shamil Asgarli}
\address{Department of Mathematics and Computer Science \\ Santa Clara University \\ 500 El Camino Real \\ Santa Clara, CA 95053, USA}
\email{sasgarli@scu.edu}

\author{Dragos Ghioca}
\address{Department of Mathematics, University of British Columbia, Vancouver, BC V6T 1Z2, Canada}
\email{dghioca@math.ubc.ca}


\begin{abstract}
For every prime power $q$, we determine the largest projective dimension of a linear system of degree $d$ hypersurfaces in $\PP^n$ over $\F_q$ whose $\F_q$-rational members are all geometrically irreducible. For $n,d\ge2$, we show that this dimension is $\binom{n+d-1}{n-1}-1$, except when $d=2$ and $n$ is odd, in which case it is $\binom{n+1}{2}-2$. 
\end{abstract}

\maketitle

\section{Introduction}\label{sec:intro}

Let $\F_q$ be a finite field and $S_j=\F_q[x_0,\ldots,x_n]_j$ the space of homogeneous polynomials (or \emph{forms}) of degree $j$. An $\F_q$-linear subspace $W\subseteq S_d$ defines a linear system of hypersurfaces in $\PP^n$ of projective dimension $\dim W-1$. Its \emph{$\F_q$-rational members} are the hypersurfaces defined by the nonzero forms in $W$. A hypersurface over $\F_q$ is \emph{geometrically irreducible} if its defining form is irreducible over $\overline{\F}_q$. In this paper, we study the following natural question: how large can a linear system be if all of its $\F_q$-rational members are geometrically irreducible?

We set $G_q(n,d)$ to be the largest projective dimension of such a system. Similarly, we set $H_q(n,d)$ to be the largest projective dimension of a linear system in which no $\F_q$-rational member has a linear factor over $\overline{\F}_q$. Assume from now on that $d\ge2$. Then the second condition is weaker than the first, so $G_q(n,d)\le H_q(n,d)$. In our previous paper \cite[Problems~6 and~7]{AG}, we asked for the exact values of $G_q(n,d)$ and $H_q(n,d)$. Under either condition, no member of the system contains the hyperplane $x_0=0$, so setting $x_0=0$ embeds the system into the space of forms of degree $d$ in $x_1,\ldots,x_n$. The latter space has dimension $\binom{n+d-1}{n-1}$, and hence
\begin{equation}\label{eq:upper}
G_q(n,d)\le H_q(n,d)\le\binom{n+d-1}{n-1}-1.
\end{equation}
If we require all $\F_q$-rational members to be smooth, then the maximum is $n$ whenever the characteristic of $\F_q$ does not divide $\gcd(d,n+1)$; see \cite{AGR23}. If we ask only for irreducibility over $\F_q$, then the upper bound in \eqref{eq:upper} is attained, by \cite[Theorem~1.3(c)]{AGR24} for $q>2$ and by \cite[Theorem~1.4 with $i=d$]{ALY} for all $q$. Our main result asserts that the bound is also attained for geometric irreducibility over every finite field, with one family of exceptions.

\begin{theorem}\label{thm:general}
For every prime power $q$ and all $n,d\ge2$,
\[
G_q(n,d)=H_q(n,d)=\binom{n+d-1}{n-1}-1-
\begin{cases}
1 & \text{if $d=2$ and $n$ is odd},\\
0 & \text{otherwise}.
\end{cases}
\]
\end{theorem}

Theorem~\ref{thm:general} answers both questions from our paper \cite{AG}. Except when $d=2$ and $n$ is odd, the maximum is the same as for irreducibility over $\F_q$. Moreover, the equality $G_q(n,d)=H_q(n,d)$ holds in all cases, as was expected in \cite{AG} at least when $q$ is large in terms of $n$ and $d$. For plane cubics, we obtain $G_q(2,3)=3$, which proves \cite[Conjecture~4]{AG}. The linear system of plane cubics constructed in \cite[Section~3]{AG} also has projective dimension $3$, but one of its $\F_q$-rational members is geometrically reducible.

More broadly, let $\mathcal P$ be a property of hypersurfaces. One way to show that many hypersurfaces over $\F_q$ satisfy $\mathcal P$ is to prove that their proportion among all hypersurfaces of degree $d$ in $\PP^n$ tends to $1$ as $d\to\infty$. For geometric irreducibility, this was proved by Poonen \cite[Proposition~2.7]{Poo}; see also \cite{GVZ} for explicit estimates in terms of $q$, $n$ and $d$. Another way is to fix $d$, and to look for a large linear system whose $\F_q$-rational members all satisfy $\mathcal P$; see \cite{AGR23} for smooth hypersurfaces, and \cite{AGY} for pencils of nonblocking hypersurfaces. For geometric irreducibility, Theorem~\ref{thm:general} determines the largest dimension of such a linear system for every fixed degree $d\ge2$.

\subsection*{Outline of the proof}
For most pairs $(n,d)$, we adapt the orbit construction of \cite[Section~7]{AGR24}. We take $W$ to be the space of all forms of degree $d$ that vanish at a well-chosen point $P$ defined over an extension of $\F_q$. In \cite{AGR24}, the point is chosen so that no nonzero form of degree $d-1$ over $\F_q$ vanishes at it, which makes every $\F_q$-rational member irreducible over $\F_q$. To exclude conjugate factors as well, we also require, for every prime $\ell$ dividing $d$, that no nonzero form of degree $d/\ell$ over $\F_{q^\ell}$ vanishes at $P$. When $q\ge3$, a counting argument, which builds on the methods of \cite[Section~5]{ALY}, shows that a suitable $P$ exists.

However, four cases need separate arguments. For quadrics, the upper bound is not attained when $n$ is odd. For plane quartics and plane cubics, no such point $P$ gives a large enough space $W$, so we construct $W$ in a different way. For the remaining pairs when $q=2$, the counting argument has to be refined, using ideas from \cite[Section~6]{ALY}. This leaves $21$ pairs, for which we give $P$ explicitly in Appendix~\ref{sec:table}. The proof is divided as follows.
\begin{center}
\begin{tabular}{l|l|l}
 Case & Field & Treated in\\ \hline
 $d=2$ & all $q$ & Section~\ref{sec:quadrics}\\
 $(n,d)=(2,4)$ & all $q$ & Section~\ref{sec:quartics}\\
 $(n,d)=(2,3)$ & all $q$ & Section~\ref{sec:cubic}\\
 all other $(n,d)$ & $q\ge3$ & Section~\ref{sec:orbit}\\
 all other $(n,d)$ & $q=2$ & Section~\ref{sec:two}
\end{tabular}
\end{center}
Together with \eqref{eq:upper}, the results of these sections prove
Theorem~\ref{thm:general}.

\subsection*{Two facts about finite fields}
We will repeatedly use two standard facts. The first describes how an irreducible polynomial over $\F_q$ factors over $\overline{\F}_q$, and the second concerns linear independence over extension fields.

Let $\sigma$ denote the $q$-power Frobenius, acting on polynomials through their coefficients. The \emph{absolute factors} of an irreducible polynomial $F$ over $\F_q$ are its irreducible factors over $\overline{\F}_q$, up to scaling. The map $\sigma$ permutes these factors. The product of the distinct factors in any one orbit is fixed by $\sigma$ up to scaling, so we can rescale it to have coefficients in $\F_q$. Since it divides $F$, it equals $F$ up to a scalar. Thus, the absolute factors of $F$ are distinct and form a single orbit. If this orbit has size $s$, then each factor can be scaled to be defined over $\F_{q^s}$ and has degree $(\deg F)/s$.

For the second fact, suppose that $\gcd(r,s)=1$. Then elements of $\F_{q^r}$ that are linearly independent over $\F_q$ remain independent over $\F_{q^s}$. Indeed, a basis of $\F_{q^r}$ over $\F_q$ spans the compositum $\F_{q^{rs}}$ over $\F_{q^s}$. Since $\F_{q^{rs}}$ has degree $r$ over $\F_{q^s}$, these $r$ elements remain a basis. 

\section*{Acknowledgments}
We thank Alex Reddel for sending us a Lean formalization that resolves the special case of  Theorem~\ref{thm:general} where $(n, d)=(2,3)$ (this case was one of our conjectures \cite[Conjecture~4]{AG}).   Although this paper does not rely on any Lean code, his communication encouraged us to revisit the conjecture.

\section*{AI disclosure}
This paper grew out of questions that we posed in \cite{AG}. The initial proof of Theorem~\ref{thm:general} was generated by ChatGPT 6.3 Astra after several rounds of interaction with us. We verified all the arguments independently, reorganized the material, added details, and rewrote the proof to make each step clear. We also used Claude Opus 5.6 to help revise the exposition, edit the Python script (Appendix~\ref{sec:table}), and proofread the final version. Any mistakes that remain are, of course, our own.

\section{Quadrics}\label{sec:quadrics}

\begin{proposition}\label{prop:quadrics}
For every $q$ and $n\ge2$, we have
\[
G_q(n,2)=H_q(n,2)=
\begin{cases}
\binom{n+1}{2}-1 & \text{if $n$ is even},\\[6pt]
\binom{n+1}{2}-2 & \text{if $n$ is odd}.
\end{cases}
\]
\end{proposition}

\begin{proof}
A nonzero quadratic form over $\F_q$ is reducible over $\overline{\F}_q$ precisely when it is a product of two linear forms over $\F_{q^2}$. In this case, we say that the form \emph{splits}. In particular, we have $G_q(n,2)=H_q(n,2)$.

For convenience, we write $r=n+1$ for the number of variables. Let $e=r$ if $r$ is odd, and $e=r+1$ if $r$ is even, so that $e$ is always odd. Choose a point $P=(a_0:\cdots:a_n)\in\PP^n(\F_{q^e})$ whose $r$ coordinates $a_0,\ldots,a_n$ are linearly independent over $\F_q$, which is possible because $e\ge r$. Since $e$ is odd, the coordinates remain independent over $\F_{q^2}$. Thus, no nonzero linear form over $\F_{q^2}$ vanishes at $P$. In particular, no split quadric passes through $P$.

Vanishing at $P$ for an element in $S_2$ imposes at most $e$ linear conditions over $\F_q$; consequently, the quadratic forms over $\F_q$ that vanish at $P$ form a space of vector dimension at least
\[
\binom{r+1}{2}-e=
\begin{cases}
\binom r2 & \text{if $r$ is odd},\\[6pt]
\binom r2-1 & \text{if $r$ is even},
\end{cases}
\]
and no nonzero form in this space splits. For odd $r$, this attains the upper bound in \eqref{eq:upper}. For even $r$, this is the value claimed in the proposition, and it remains to show that it is optimal. Since \eqref{eq:upper} bounds the vector dimension by $\binom r2$, we only need to rule out a space of dimension exactly $\binom r2$.

Suppose, for contradiction, that $r$ is even and that $W\subset S_2$ is a subspace of dimension $\binom r2$ that contains no nonzero split quadric. Since $\dim S_2=\binom{r+1}{2}$, the subspace $W$ has codimension $r$. Let $V=S_1$ and $U=S_2/W$, both of which have dimension $r$. Consider the symmetric bilinear map
\[
\mu\colon V\times V\longrightarrow U,\qquad (L,M)\longmapsto LM\bmod W.
\]
Let $L\ne0$. If $\mu(L,M)=0$, then $LM\in W$, which forces $M=0$ since $W$ contains no nonzero split quadric. Thus, the linear map $\mu(L,\cdot)\colon V\to U$ is injective, and it is bijective because $\dim V=\dim U$. It follows that for every nonzero $\lambda\in U^*$, the symmetric bilinear form $\lambda\circ\mu$ is nondegenerate. Indeed, suppose that $\lambda(\mu(L,M))=0$ for some $L\ne0$ and all $M\in V$. Since $\mu(L,\cdot)$ is surjective, $\lambda$ vanishes on all of $U$, a contradiction.

Let $V'=V\otimes_{\F_q}\F_{q^2}$ be the space of linear forms over $\F_{q^2}$, and extend $\mu$ to an $\F_{q^2}$-bilinear map $V'\times V'\to U\otimes_{\F_q}\F_{q^2}$. Recall that $\sigma$ denotes the $q$-power Frobenius acting on coefficients, so that applying $\sigma$ twice is the identity on $V'$. If a nonzero $v\in V'$ satisfies
\begin{equation}\label{eq:mu}
\mu(v,v^\sigma)=0,
\end{equation}
then $vv^\sigma$ is a nonzero split quadric over $\F_q$ that lies in $W$. We will reach a contradiction by showing that \eqref{eq:mu} has a nonzero solution.

By symmetry of $\mu$, the element $\mu(v,v^\sigma)$ is fixed by $\sigma$, which means that it lies in $U$. Thus, \eqref{eq:mu} holds if and only if $\lambda(\mu(v,v^\sigma))=0$ for all $\lambda\in U^*$. For $\lambda\ne0$, the function $v\mapsto\lambda(\mu(v,v^\sigma))$ is a nondegenerate Hermitian form on $V'$. By the classification of such forms over finite fields \cite[Corollary to Theorem~4.1]{BC}, it becomes $\sum_{i=1}^r v_i^{q+1}$ in suitable coordinates on $V'$.

We now count the common zeros of these forms. Let $\chi$ be a nontrivial additive character of $\F_q$. Since every element of $\F_q^*$ is the norm of exactly $q+1$ elements of $\F_{q^2}$, we have
\[
\sum_{z\in\F_{q^2}}\chi(z^{q+1})
=1+(q+1)\sum_{a\in\F_q^*}\chi(a)=-q.
\]
By the orthogonality of characters on $U$, the number of solutions $v\in V'$ of \eqref{eq:mu} is
\begin{align*}
\frac1{q^r}\sum_{\lambda\in U^*}\,\sum_{v\in V'}
\chi\bigl(\lambda(\mu(v,v^\sigma))\bigr)
&=\frac1{q^r}\biggl(q^{2r}+\sum_{\lambda\ne0}\,\sum_{v\in V'}
\chi\bigl(\lambda(\mu(v,v^\sigma))\bigr)\biggr)\\
&=\frac1{q^r}\biggl(q^{2r}+\sum_{\lambda\ne0}\Bigl(\,
\sum_{z\in\F_{q^2}}\chi(z^{q+1})\Bigr)^{r}\biggr)\\
&=\frac1{q^r}\bigl(q^{2r}+(q^r-1)(-q)^r\bigr)=2q^r-1.
\end{align*}
Here the first line separates the term $\lambda=0$, the second uses the diagonal form $\sum_{i=1}^r v_i^{q+1}$, and the last uses the character sum computed above and the fact that $r$ is even.  As $2q^r-1>1$, equation \eqref{eq:mu} has a nonzero solution, which gives the desired contradiction.
\end{proof}

\begin{remark}\label{rem:quadrics}
The upper bounds in Proposition~\ref{prop:quadrics} can also be derived from known results. A nonzero quadratic form splits exactly when its rank is at most two, so we are asking for the largest space of quadratic forms in $n+1$ variables whose nonzero elements have rank at least three. In the terminology of Schmidt \cite{Sch}, such a space is an additive $3$-code. His bounds for $3$-codes in $n+1$ variables, given in \cite[Theorem~4.3]{Sch} for odd $q$ and in \cite[Theorem~4.5]{Sch} for even $q$, show that its vector dimension is at most $\binom{n+1}{2}$ if $n$ is even and at most $\binom{n+1}{2}-1$ if $n$ is odd. The count of common zeros in our proof is a special case of a formula of Dumas, Gow and Sheekey \cite[Theorem~1]{DGS}. When $n$ is even, the same count gives only the solution $v=0$, which does not produce a split quadric in $W$. This explains why the answer depends on the parity of $n$.
\end{remark}

\section{The general case}\label{sec:orbit}

Let $d\ge3$. In this section, we construct $W$ as the space of all forms of degree $d$ over $\F_q$ that vanish at a suitable point $P$, defined over an extension $\F_{q^m}$ of $\F_q$.

We first explain the choice of $m$. No nonzero form $A$ of degree $d-1$ over $\F_q$ can vanish at $P$, since otherwise $W$ would contain the reducible form $x_0A$. In other words, the linear map $S_{d-1}\to\F_{q^m}$ that sends $A$ to $A(P)$ must be injective. This is only possible if $m\ge\dim S_{d-1}$. On the other hand, a larger $m$ can impose more linear conditions on $W$, so we take $m=\dim S_{d-1}$.

We fix the following notation for the rest of the section:
\[
N_j=\dim S_j=\binom{n+j}{n}.
\]
In particular, $m=\dim S_{d-1}=N_{d-1}$.

We work with points of the form $P=(1:a)$ with $a\in\F_{q^m}^n$. For such a point, let
\[
W_P=\{F\in S_d:F(P)=0\}.
\]
Since $F(P)$ lies in $\F_{q^m}$, which has dimension $m$ over $\F_q$, the equation $F(P)=0$ amounts to at most $m$ linear conditions over $\F_q$ on the coefficients of $F$. Hence,
\begin{equation}\label{eq:dimWP}
\dim W_P\ge N_d-m=\binom{n+d}{n}-\binom{n+d-1}{n}=\binom{n+d-1}{n-1}.
\end{equation}

\begin{proposition}\label{prop:large}
Let $q\ge3$, $n\ge2$ and $d\ge3$, and suppose that $(n,d)$ is neither $(2,3)$ nor $(2,4)$. Then there is a point $P=(1:a)$ with $a\in\F_{q^m}^n$ such that every nonzero form in $W_P$ is geometrically irreducible.
\end{proposition}

By \eqref{eq:dimWP}, the space $W_P$ in the proposition attains the upper bound \eqref{eq:upper}. This proves Theorem~\ref{thm:general} for these values of $q$, $n$ and $d$.

The proof has two steps. First, we show that every nonzero form in $W_P$ is geometrically irreducible if and only if $P$ satisfies finitely many conditions. Each condition says that no nonzero form of a certain degree, over a certain extension of $\F_q$, vanishes at $P$. Second, we count the points $a\in\F_{q^m}^n$ for which at least one of these conditions fails, and show that there are fewer than $q^{mn}$ of them. Since $\F_{q^m}^n$ has $q^{mn}$ points in total, at least one point satisfies all the conditions.

We use the assumption $q\ge3$ only at the end of the second step. Until then, we allow $q$ to be arbitrary, because Section~\ref{sec:two} uses the same estimates for $q=2$.

\subsection*{Evaluation at a point}
We now state the conditions on $P$ precisely. Let $s$ be a divisor of $m$, so that $\F_{q^s}$ is a subfield of $\F_{q^m}$. For each $j\ge1$, consider the $\F_{q^s}$-linear evaluation map
\begin{align*}
\ev_{s,j}\colon\F_{q^s}[x_0,\ldots,x_n]_j&\longrightarrow\F_{q^m},\\
F&\longmapsto F(P)=F(1,a).
\end{align*}
We say that $P$ \emph{passes the test} $(s,j)$ if $\ev_{s,j}$ is injective, that is, if no nonzero form of degree $j$ over $\F_{q^s}$ vanishes at $P$.

It is convenient to express this in terms of $a$. Setting $x_0=1$ identifies the forms of degree $j$ in $x_0,\ldots,x_n$ with the polynomials of degree at most $j$ in $x_1,\ldots,x_n$. Thus, $P$ passes the test $(s,j)$ if and only if no nonzero polynomial of degree at most $j$ over $\F_{q^s}$ vanishes at $a$.

\begin{lemma}\label{lem:tests}
Every nonzero form in $W_P$ is geometrically irreducible if and only if
$P$ passes the test $(1,d-1)$ and the test $(\ell,d/\ell)$ for every
prime $\ell$ dividing $\gcd(m,d)$.
\end{lemma}

\begin{proof}
Suppose first that $P$ fails one of these tests. If a nonzero form $A\in S_{d-1}$ vanishes at $P$, then $W_P$ contains the reducible form $x_0A$. If a nonzero form of degree $d/\ell$ over $\F_{q^\ell}$ vanishes at $P$, then $W_P$ contains the product of its $\ell$ conjugates, which is geometrically reducible.

Conversely, suppose that $P$ passes all of these tests. Then no nonzero form over $\F_q$ of degree at most $d-1$ vanishes at $P$, since otherwise we could multiply it by a power of $x_0$ to obtain one of degree $d-1$. Hence, every nonzero $F\in W_P$ is irreducible over $\F_q$. If $F$ is geometrically reducible, then it is a product of $s$ conjugate forms over $\F_{q^s}$ for some $s>1$ dividing $d$. Let $\ell$ be a prime dividing $s$. By grouping these $s$ factors into $\ell$ products of $s/\ell$ factors each, we can write $F$ as a product of $\ell$ conjugate forms of degree $d/\ell$ over $\F_{q^\ell}$. One of these forms vanishes at $P$.

If $\ell$ divides $m$, this contradicts the test $(\ell,d/\ell)$. If $\ell$ does not divide $m$, then $\gcd(\ell,m)=1$. Since no nonzero form of degree $d/\ell$ over $\F_q$ vanishes at $P$, the values at $P$ of the monomials of degree $d/\ell$ are linearly independent over $\F_q$. They remain independent over $\F_{q^\ell}$, which means that no nonzero form of degree $d/\ell$ over $\F_{q^\ell}$ vanishes at $P$, again a contradiction.
\end{proof}
\begin{remark}
\label{rem:excluded_cases}
Let $\ell$ be a prime dividing $\gcd(m,d)$. The domain and target of $\ev_{\ell,d/\ell}$ have dimensions $N_{d/\ell}$ and $m/\ell$ over $\F_{q^\ell}$, respectively. Consequently, $P$ can pass the test $(\ell,d/\ell)$ only if $\ell N_{d/\ell}\le m$. For plane quartics, we have $m=10$, and taking $\ell=2$ would give $12\le10$. For plane cubics, we have $m=6$, and taking $\ell=3$ would give $9\le6$. Hence, no point $P$ works in these two cases, and we exclude them for the rest of this section.
\end{remark}
Whenever the dimension inequalities hold, \cite[Theorem~1.2]{ALY} gives a
suitable point for each evaluation map separately. We need a single point
that passes all the tests.

\subsection*{Counting the exceptional points}
Let $\mathcal E$ be the set of $a\in\F_{q^m}^n$ for which the point $P=(1:a)$ fails at least one of the tests in Lemma~\ref{lem:tests}. To prove Proposition~\ref{prop:large}, we need to show that $|\mathcal E|<q^{mn}$. In this subsection, we find an upper bound for $|\mathcal E|$.

By definition, each $a\in\mathcal E$ is a zero of a nonzero polynomial of degree at most $d-1$ over $\F_q$, or of a nonzero polynomial of degree at most $d/\ell$ over $\F_{q^\ell}$ for some prime $\ell$ dividing $\gcd(m,d)$. We count these points in two steps. First, we count the zeros of the absolutely irreducible polynomials of degree at most $d-1$ over $\F_q$. We will see that every other point of $\mathcal E$ is a zero of a nonzero polynomial of degree at most $d/2$ over a larger field, and we bound the number of such points separately. This is similar to the approach in \cite[Lemmas~5.1 and~5.2]{ALY}, except that we also have to consider polynomials over extensions of $\F_q$.

We use the following estimates of Cafure and Matera \cite[Lemma~2.1, Theorems~5.2 and~7.1]{CM}. An affine variety over $\F_{q^m}$ of dimension $r$ and degree $\delta$ has at most $\delta q^{mr}$ points over $\F_{q^m}$. If it is absolutely irreducible, and either it is a hypersurface or $q^m>2(r+1)\delta^2$, then the number of these points differs from $q^{mr}$ by at most $\Delta(\delta)q^{mr}$, where
\begin{equation}
\label{eq:delta}
\Delta(\delta) \colonequals (\delta-1)(\delta-2)q^{-m/2}
+5\delta^{13/3}q^{-m}.
\end{equation}
We also use that a nonzero polynomial of degree at most $j$ in $n$ variables has at most $jq^{m(n-1)}$ zeros in $\F_{q^m}^n$, even if its coefficients lie in $\overline{\F}_q$.

Let $\mathcal H$ consist of the nonconstant absolutely irreducible polynomials of degree at most $d-1$ in $n$ variables over $\F_q$, taken up to scalars. Write
\[
\mathcal Z=\{a\in\F_{q^m}^n:f(a)=0\text{ for some }f\in\mathcal H\},\qquad
I=\#\{(a,f)\in\F_{q^m}^n\times\mathcal H:f(a)=0\}.
\]
Since $I$ counts each point of $\mathcal Z$ at least once, we have $|\mathcal Z|\le I$. The main contribution to $I$ comes from the polynomials in $\mathcal H$ of degree $d-1$. Up to scalars, there are about $q^m/(q-1)$ of them, and each vanishes at about $q^{m(n-1)}$ of the $q^{mn}$ points of $\F_{q^m}^n$. Together they cover at most about $q^{mn}/(q-1)$ points. For $q\ge3$, at least about half of the points remain. For $q=2$, this bound is about $2^{mn}$, which is the total number of points, so we need a more precise count. We treat this case separately in Section~\ref{sec:two}.

To count the points of $\mathcal E\setminus\mathcal Z$, we use polynomials of degree at most $h_s=\lfloor d/s\rfloor$ over $\F_{q^s}$. Here $s\in\mathcal S$, where $\mathcal S$ consists of $2,\ldots,d-1$, together with $d$ if $d$ is a prime dividing $m$.

\begin{lemma}\label{lem:count}
We have
\begin{align}
|\mathcal Z|\le I&\le\frac{q^m-q^{N_{d-2}}}{q-1}\bigl(1+\Delta(d-1)\bigr)q^{m(n-1)},
\label{eq:inc}\\
|\mathcal E|&\le |\mathcal Z|+q^{m(n-1)}
\sum_{s\in\mathcal S}\frac{h_s\,q^{sN_{h_s}}}{q^s-1}.
\label{eq:extra}
\end{align}
\end{lemma}

\begin{proof}
There are $q^m-q$ nonconstant polynomials of degree at most $d-1$ over $\F_q$. At least $q^{N_{d-2}}-q$ of them are reducible, namely the products of $x_1$ with the nonconstant polynomials of degree at most $d-2$. Up to scalars, this gives $|\mathcal H|\le(q^m-q^{N_{d-2}})/(q-1)$. Since $\Delta$ is increasing, each $f\in\mathcal H$ has at most $(1+\Delta(d-1))q^{m(n-1)}$ zeros in $\F_{q^m}^n$, which yields \eqref{eq:inc}.

Let $a\in\mathcal E\setminus\mathcal Z$. If $P$ fails the test $(1,d-1)$, then $a$ is a zero of an irreducible polynomial of degree at most $d-1$ over $\F_q$. Since $a\notin\mathcal Z$, this polynomial is a product of $s$ conjugate factors over $\F_{q^s}$ for some $2\le s\le d-1$. One of them vanishes at $a$ and has degree at most $\lfloor (d-1)/s\rfloor\le h_s$. If instead $P$ fails the test $(\ell,d/\ell)$ for a prime $\ell$, we take $s=\ell$. In either case, $a$ is a zero of a nonzero polynomial of degree at most $h_s$ over $\F_{q^s}$ with $s\in\mathcal S$. For each $s$, there are $(q^{sN_{h_s}}-1)/(q^s-1)$ such polynomials up to scalars, and each has at most $h_sq^{m(n-1)}$ zeros in $\F_{q^m}^n$. Summing over $s\in\mathcal S$ gives \eqref{eq:extra}.
\end{proof}

\subsection*{The numerical bounds}
To use \eqref{eq:extra}, we need to compare the exponents $sN_{h_s}$ with $m$. For real $u\ge0$, we write $N_u=\prod_{i=1}^n\frac{u+i}{i}$, which extends our earlier definition of $N_j$ for integers $j$.

\begin{lemma}\label{lem:arith}
Let $s\in\mathcal S$. If $d\ge4$, then $sN_{h_s}\le2N_{d/2}$. Moreover, for all $d\ge3$, we have
\[
sN_{h_s}\le m-\max\{0,d-5\}.
\]
\end{lemma}

\begin{proof}
We start with the first claim. For $n=2$, the function $N_u/u=(u+3+2/u)/2$ takes the same value at $1$ and $2$ and increases on $[2,\infty)$. Each additional variable multiplies it by a positive increasing function of $u$, so $N_1\le N_2/2$, with equality only for $n=2$, and $N_u/u$ increases on $[2,\infty)$ for every $n\ge2$. Suppose that $d\ge 4$, so that $d/2\ge2$. Since $h_s$ is an integer between $1$ and $d/2$, and $sh_s\le d$, we get
\[
sN_{h_s}\le d\,\frac{N_{h_s}}{h_s}\le d\,\frac{N_{d/2}}{d/2}=2N_{d/2}.
\]

For the second claim, we keep $d$ fixed and reduce to the smallest possible value of $n$. Let $0\le u<d-1$. In the ratio
\[
\frac{N_u}{N_{d-1}}=\prod_{i=1}^n\frac{u+i}{d-1+i},
\]
every factor is less than $1$, so the ratio decreases as $n$ increases. Let $c>0$, and suppose that $cN_u\le m=N_{d-1}$ for some $n$. Then this also holds for all larger $n$. Moreover, $m-cN_u=m(1-cN_u/m)$ increases with $n$, since both factors are nonnegative and increasing. Therefore, it suffices to check the smallest $n$ in each case. Recall that $(n,d)$ is neither $(2,3)$ nor $(2,4)$.

For $d\ge6$, we use the first claim. For $n=2$, we have
\[
m-2N_{d/2}=\frac{d^2-4d-8}{4}\ge d-5,
\]
where the inequality is equivalent to $(d-2)(d-6)\ge0$. For $d=5$ and $n=2$, the values of $sN_{h_s}$ for $s=2,3,4,5$ are $12,9,12,15$, all at most $m=15$. For $d=4$ and $n=3$, the first claim gives $sN_{h_s}\le2N_2=20=m$. For $d=3$ and $n=4$, we have $sN_{h_s}\le3N_1=15=m$. In the remaining case $d=n=3$, we have $m=10$, so $\mathcal S=\{2\}$ and $2N_1=8$.
\end{proof}

\subsection*{Completion of the general case for \texorpdfstring{$q\ge3$}{q >= 3}}
\begin{proof}[Proof of Proposition~\ref{prop:large}]
We show that $|\mathcal E|<q^{mn}$. Since $(n,d)\ne(2,3)$, we have $m\ge10$. Also, $(d-1)^2\le d(d+1)\le2m$, so
\[
(d-1)^{13/3}=(d-1)^2(d-1)^{7/3}\le (d-1)^2(2m)^{7/6}.
\]
Since $5(2m)^{7/6}\le3^{m/2}$ for $m\ge10$, both terms of $\Delta(d-1)$ are at most $(d-1)^2q^{-m/2}$. Hence,
\[
\Delta(d-1)\le 2(d-1)^2q^{-m/2}\le4m\,3^{-m/2}\le40/243<1/5.
\]
The factor $1/(q-1)$ in \eqref{eq:inc} is at most $\frac12$, so $|\mathcal Z|\le\frac12\cdot\frac65\,q^{mn}=\frac35\,q^{mn}$. By Lemma~\ref{lem:arith}, we also have $h_s q^{sN_{h_s}}\le2q^m$ for every $s\in\mathcal S$. Indeed, if $d\le5$, then $h_s\le2$ and $sN_{h_s}\le m$. If $d\ge6$, then $h_s\le d/2$ and $sN_{h_s}\le m-(d-5)$, so $h_sq^{sN_{h_s}}\le(d/2)\,3^{-(d-5)}q^m\le q^m$. Finally, we have
\[
\sum_{s\ge2}\frac1{q^s-1} \le\sum_{s\ge2}\frac1{3^s-1} \le\frac98\sum_{s\ge2}\frac1{3^s}=\frac3{16},
\]
so the bound \eqref{eq:extra} gives
\[
|\mathcal E|\le\frac35\,q^{mn}+q^{m(n-1)}\cdot2q^m\cdot\frac3{16}=\frac{39}{40}\,q^{mn}<q^{mn}.
\]
By Lemma~\ref{lem:tests}, the point $P=(1:a)$ has the desired property for any $a\in\F_{q^m}^n\setminus\mathcal E$.
\end{proof}

\section{Plane quartics}\label{sec:quartics}

We turn to the plane quartics and the plane cubics, which were excluded in the previous section. We begin with quartics in this section, because the proof is closer to the general case; the case of cubics is considered in the next section.

\begin{proposition}\label{prop:quartics}
For every $q$, there is a five-dimensional subspace of $\F_q[x,y,z]_4$
whose nonzero members are all geometrically irreducible.
\end{proposition}

As in the general case, we start with the forms that vanish at a point $P$, which now has degree seven. Some of these forms are reducible, so we choose a subspace that avoids them.

\subsection*{Quartics through a point of degree seven}
Choose $\theta\in\F_{q^7}\setminus\F_q$ and let $P=(1:\theta:\theta^3)$. Let $I_j$ be the space of forms of degree $j$ in $\F_q[x,y,z]$ that vanish at $P$. Since $7$ is prime, $1,\theta,\ldots,\theta^6$ form a basis of $\F_{q^7}$ over $\F_q$. At $P$, the six quadratic monomials take the values $\theta^i$ for $i\in\{0,1,2,3,4,6\}$, which are independent over $\F_q$. The values of the cubic monomials include this basis, and so do those of the quartic monomials. Hence, evaluation at $P$ maps $S_3$ and $S_4$ onto $\F_{q^7}$, with kernels $I_3$ and $I_4$, so
\[
\dim I_3=\binom{5}{2}-7=3,\qquad \dim I_4=\binom{6}{2}-7=8.
\]

Let $F$ be a nonzero form in $I_3$ or $I_4$, and let $G$ be an absolutely irreducible factor of $F$ through $P$, defined up to scaling over $\F_{q^s}$ with $s$ minimal. The product of the $s$ conjugates of $G$ divides $F$, which gives $s\deg G\le 4$. Since $\gcd(s,7)=1$, the six quadratic values are still independent over $\F_{q^s}$. Therefore, $\deg G\ge 3$ and $s=1$. Every nonzero cubic in $I_3$ is then geometrically irreducible, and the geometrically reducible forms in $I_4$ are the products
\[
LC,\quad\text{where }0\ne L\in S_1\text{ and }0\ne C\in I_3.
\]

\begin{lemma}\label{lem:relation}
Let $C_1,C_2,C_3$ be a basis of $I_3$. Up to scalars, there is a unique nonzero relation
\[
L_1C_1+L_2C_2+L_3C_3=0,\quad\text{where }L_1,L_2,L_3\in S_1.
\]
Moreover, $L_1,L_2,L_3$ form a basis of $S_1$.
\end{lemma}

\begin{proof}
Consider the linear map $S_1\otimes I_3\to I_4$ given by multiplication. It maps a space of dimension $9$ to a space of dimension $8$, so its kernel is nonzero. A nonzero element of the kernel is a nonzero relation of the desired form. It remains to show that $L_1,L_2,L_3$ form a basis and that the relation is unique up to scalars. If $C,C'\in I_3$ are linearly independent, then they are coprime, as both are irreducible. Thus, if $AC+BC'=0$ for forms $A,B$ of degree at most two, then $C$ divides $B$, so $A=B=0$.

Suppose that $L_1,L_2,L_3$ are linearly dependent, say $L_3=\alpha L_1+\beta L_2$ with $\alpha,\beta\in\F_q$. Then
\[
L_1(C_1+\alpha C_3)+L_2(C_2+\beta C_3)=0.
\]
These two cubics are linearly independent, so $L_1=L_2=0$ and hence $L_3=0$, a contradiction.

Now let $M_1C_1+M_2C_2+M_3C_3=0$ be another relation. Eliminating $C_3$ gives
\[
(L_3M_1-M_3L_1)C_1+(L_3M_2-M_3L_2)C_2=0,
\]
so both coefficients vanish. Since $L_3$ divides $M_3L_1$ and is coprime to $L_1$, we get $M_3=cL_3$ for some $c\in\F_q$. It follows that $M_i=cL_i$ for all $i$.
\end{proof}

\subsection*{Avoiding the reducible quartics}
Fix a basis $C_1,C_2,C_3$ of $I_3$, and let $L_1,L_2,L_3$ be the basis of $S_1$ given by Lemma~\ref{lem:relation}. Consider the linear map
\begin{align*}
\rho\colon M_3(\F_q)&\longrightarrow I_4,\\
(a_{ij})&\longmapsto\sum_{i,j}a_{ij}L_iC_j.
\end{align*}
By Lemma~\ref{lem:relation}, the kernel of $\rho$ consists of the scalar matrices. A matrix of rank one has the form $(u_iv_j)$, and $\rho$ maps it to $(\sum_i u_iL_i)(\sum_j v_jC_j)$. Thus, the products $LC$ that we want to avoid are exactly the images of the rank-one matrices.

\begin{proof}[Proof of Proposition~\ref{prop:quartics}]
Let $K=\F_{q^3}$. By fixing a basis of $K$ over $\F_q$, we identify $M_3(\F_q)$ with the space of $\F_q$-linear maps $K\to K$. Let $\mathcal G$ be the subspace of all maps
\begin{align*}
g_{a,b}\colon K&\longrightarrow K,\\
T&\longmapsto aT+bT^q,\quad\text{where }a,b\in K.
\end{align*}
If $a$ and $b$ are not both zero, then the polynomial $aT+bT^q$ has at most $q$ roots in $K$, and the kernel of $g_{a,b}$ has dimension at most one. Therefore, $g_{a,b}$ (seen as an $\F_q$-linear map on $K$) has rank at least two. In particular, $\mathcal G$ contains no rank-one matrix, and $g_{a,b}=0$ only if $a=b=0$, so $\dim\mathcal G=6$. Since $\mathcal G$ contains the scalar matrices, which form the kernel of $\rho$ (see also Lemma~\ref{lem:relation}), the space $W=\rho(\mathcal G)$ has dimension $6-1=5$.

Suppose that $W$ contains a product $LC$. Then $LC=\rho(A)=\rho(B)$ for a rank-one matrix $A$ and some $B\in\mathcal G$. Since $A-B$ is a scalar matrix, $A$ is also in $\mathcal G$, a contradiction.
\end{proof}

\begin{remark}
The space $\mathcal G$ in the proof above is known in coding theory as a Delsarte--Gabidulin code \cite{Del,Gab}; see also \cite[Section~3.2]{Sh}. It has the largest possible dimension for a subspace of $M_3(\F_q)$ whose nonzero matrices all have rank at least two.
\end{remark}

\section{Plane cubics}\label{sec:cubic}

We now turn to plane cubics, the other case that was excluded in Section~\ref{sec:orbit}.

\begin{proposition}\label{prop:cubics}
For every $q$, there is a four-dimensional subspace of $\F_q[x,y,z]_3$ whose nonzero members are all geometrically irreducible.
\end{proposition}

If a plane cubic over $\F_q$ is geometrically reducible, then it either contains an $\F_q$-rational line or is a union of three distinct conjugate lines. For $q>2$, we construct a space $W$ of cubics that depends on a parameter $c\in\F_q\setminus\{0,-1\}$. The first possibility does not occur in $W$ for any $c$, and the second does not occur for a suitable choice of $c$. For $q=2$, there is no such parameter, and we use an example from our previous paper.

\subsection*{A seven-dimensional space of cubics}
Let $K=\F_{q^3}$, and let $\Tr$ and $\N$ be the trace and the norm from $K$ to $\F_q$. Fix a basis $e_1,e_2,e_3$ of $K$ over $\F_q$, and let
\[
X=e_1x+e_2y+e_3z,\qquad Y=X^\sigma,\qquad Z=Y^\sigma.
\]
These forms are linearly independent over $K$. Otherwise, some nonzero polynomial $c_0T+c_1T^q+c_2T^{q^2}$ would vanish at each $e_i$, and hence on all of $K$, but it has at most $q^2$ roots.

We now use $X,Y,Z$ as coordinates, and call $(1:0:0)$, $(0:1:0)$ and $(0:0:1)$ the \emph{vertices}. For a polynomial $G$ over $K$, we write $\Tr(G)=G+G^\sigma+G^{\sigma^2}$. The forms in $x,y,z$ over $\F_q$ are those fixed by $\sigma$, which permutes $X,Y,Z$ cyclically. Hence, every linear form over $\F_q$ can be written as $\Tr(uX)$ with $u\in K$. Similarly, every quadratic form over $\F_q$ that vanishes at the vertices can be written as $\Tr(vYZ)$ with $v\in K$. The cubic forms over $\F_q$ that vanish at the vertices form a space $J$ of dimension $3+3+1=7$, given by
\begin{equation}\label{eq:J}
F(\alpha,\beta,\gamma)=\Tr(\alpha X^2Y+\beta XY^2)+\gamma XYZ,\quad\text{where }\alpha,\beta\in K\text{ and }\gamma\in\F_q.
\end{equation}

\begin{remark}
Couvreur \cite[Section~3.2]{Couv} used the linear system given by $J$ to construct error-correcting codes, by evaluating its cubics at the $\F_q$-rational points of the plane. Setting $\beta=0$ gives the system from our paper \cite[Section~3]{AG}, which contains $XYZ$. To avoid $XYZ$, we let $\beta$ vary in a one-dimensional subspace of $K$ and determine $\gamma$ from $\alpha$ and $\beta$.
\end{remark}

\subsection*{The construction}
Suppose that $q>2$, and let $c\in\F_q\setminus\{0,-1\}$. Since the norm is surjective, there is an element $\eta\in K^*$ with $\N(\eta)=c$. Consider the $\F_q$-linear map
\begin{align}
\Phi\colon J&\longrightarrow K,\notag\\
F(\alpha,\beta,\gamma)&\longmapsto\gamma+\Tr(\eta^{\sigma^2}\alpha)+\frac{1+c}{\eta^\sigma}\,\beta.\label{eq:Phi}
\end{align}

Since $c\ne-1$, the last term takes every value in $K$ as $\beta$ varies. Hence, $\Phi$ is surjective, and the space $W=\ker\Phi$ has dimension $7-3=4$. We now show that, with this choice of $\Phi$, no nonzero form in $W$ has a linear factor over $\F_q$.

\subsection*{An \texorpdfstring{$\F_q$}{F\_q}-rational line factor}
Suppose that a nonzero form in $W$ has a linear factor over $\F_q$, say $\Tr(uX)$ with $u\in K^*$. Its values at the vertices are $u$, $u^\sigma$ and $u^{\sigma^2}$, which are all nonzero. As every form in $W$ vanishes at the vertices, the other factor vanishes there, so it equals $\Tr(vYZ)$ for some $v\in K^*$. Multiplying gives, in the notation of \eqref{eq:J},
\[
\Tr(uX)\Tr(vYZ)=F\bigl(uv^{\sigma^2},u^\sigma v^{\sigma^2},\Tr(uv)\bigr).
\]
Let $U=u+\eta u^\sigma$ and $V=v+\eta^{\sigma^2}v^{\sigma^2}$. Using \eqref{eq:Phi} and $\eta\eta^\sigma\eta^{\sigma^2}=c$, we obtain
\begin{align*}
\Phi\bigl(\Tr(uX)\Tr(vYZ)\bigr)
&=\Tr(uv)+\Tr(\eta^{\sigma^2}uv^{\sigma^2})+\frac{1+c}{\eta^\sigma}\,u^\sigma v^{\sigma^2}\\
&=UV+\frac1{\eta^\sigma}\,U^\sigma V^{\sigma^2}.
\end{align*}
Since the product is in $W$, we have $UV=-U^\sigma V^{\sigma^2}/\eta^\sigma$. Taking norms gives $\N(UV)=-\N(UV)/c$, which forces $UV=0$ because $c\ne-1$. If $U=0$, then $u=-\eta u^\sigma$, and if $V=0$, then $v=-\eta^{\sigma^2}v^{\sigma^2}$. In both cases, taking norms gives $c=-1$, a contradiction.

\begin{remark}
Albert \cite[equation~(3)]{A} used products of the form $UV+U^\sigma V^{\sigma^2}/\eta^\sigma$ to construct his generalized twisted fields. As shown above, such a product has no zero divisors when $c\ne-1$, and we chose $\Phi$ for this reason.
\end{remark}

\subsection*{Three conjugate lines}
Suppose that a nonzero form in $W$ defines a union of three conjugate lines over $K$. As the form vanishes at the vertex $(0:0:1)$, one of these lines passes through it, so its equation involves only $X$ and $Y$. It is not $X=0$ or $Y=0$, as the form would then be a scalar multiple of $XYZ$, which is not in $W$ because $\Phi(XYZ)=1$. Hence, the line is $X+\lambda Y=0$ for some $\lambda\in K^*$. Up to a scalar in $\F_q^*$, the form is
\[
(X+\lambda Y)(Y+\lambda^\sigma Z)(Z+\lambda^{\sigma^2}X)
=F\bigl(\lambda^{\sigma^2},\lambda\lambda^{\sigma^2},1+\N(\lambda)\bigr).
\]
Let $w=\eta\lambda$. Applying \eqref{eq:Phi} and multiplying by $c$, we obtain
\[
c+\N(w)+c\Tr(w)+(1+c)w\,w^{\sigma^2}=0.
\]
The first three terms are in $\F_q$ and $c\ne-1$, so $w\,w^{\sigma^2}=\N(w)/w^\sigma$ is in $\F_q^*$. Hence, $w$ is also in $\F_q^*$, and the equation becomes
\[
w^3+(c+1)w^2+3cw+c=0.
\]
The next lemma shows that, for a suitable choice of $c$, this equation has no solution $w\in\F_q$.

\begin{lemma}\label{lem:parameter}
For every $q>2$, there exists $c\in\F_q\setminus\{0,-1\}$ such that
\[
p_c(T)=T^3+(c+1)T^2+3cT+c
\]
has no root in $\F_q$.
\end{lemma}

\begin{proof}
Suppose that, for every $c\in\F_q\setminus\{0,-1\}$, the polynomial $p_c$ has a root $w\in\F_q$. As $p_c(0)=c$ and $p_c(-1)=-c$ are nonzero, we have $w\ne0,-1$. Solving $p_c(w)=0$ for $1/c$ gives
\[
\frac1c=h(w),\qquad\text{where}\qquad
h(w)=-\frac{w^2+3w+1}{w^2(w+1)}
=-\frac1{w^2}-\frac2w+\frac1{w+1}.
\]
As $c$ runs through $\F_q\setminus\{0,-1\}$, so does $1/c$. Hence, every element of $\F_q\setminus\{0,-1\}$ is equal to $h(w)$ for some $w$ in the same set. This set is finite, so $h$ permutes it.

In characteristic $3$, we have $h(1)=-1$, a contradiction. In any other characteristic, we have $q>3$, so $\F_q^*$ is cyclic of order greater than $2$. Therefore, the sums of $w$, $1/w$ and $1/w^2$ over all $w\in\F_q^*$ are zero. Removing the term $w=-1$ gives the first two sums below, and the third follows because $w+1$ runs through all elements of $\F_q^*$ except $1$:
\[
\sum_{w\ne0,-1}\frac1w=1,\qquad
\sum_{w\ne0,-1}\frac1{w^2}=-1,\qquad
\sum_{w\ne0,-1}\frac1{w+1}=-1.
\]
By the formula for $h$, we get $\sum_{w\ne0,-1}h(w)=1-2-1=-2$. As $h$ permutes $\F_q\setminus\{0,-1\}$, this sum is also equal to $\sum_{w\ne0,-1}w=1$. Therefore, $3=0$ in $\F_q$, a contradiction.
\end{proof}

\begin{proof}[Proof of Proposition~\ref{prop:cubics}]
For $q=2$, let $W$ be the span of the four linearly independent forms
\[
x^2y+x^2z+y^2z,\qquad x^3+yz^2,\qquad xy^2+y^3+xyz+xz^2,\qquad x^2y+xy^2+xz^2+z^3.
\]
In our previous paper \cite[Appendix~A]{AG}, we checked by computer that every nonzero form in $W$ is geometrically irreducible. For $q>2$, let $W=\ker\Phi$ with $c$ as in Lemma~\ref{lem:parameter}. Then $\dim W=4$, and every nonzero form in $W$ is geometrically irreducible, as we have excluded both possible factorizations.
\end{proof}

\section{The general case over \texorpdfstring{$\F_2$}{F\_2}}\label{sec:two}

We keep the notation of Section~\ref{sec:orbit}, and assume that $q=2$, $d\ge3$ and $(n,d)\ne(2,3),(2,4)$. The main result of this section is the following.

\begin{proposition}\label{prop:two}
The conclusion of Proposition~\ref{prop:large} also holds for $q=2$.
\end{proposition}

\subsection*{Strategy for proving Proposition~\ref{prop:two}}

For $q=2$, the bound \eqref{eq:inc} becomes
\begin{equation}\label{eq:incTwo}
|\mathcal Z|\le I\le (2^m-2^{N_{d-2}})(1+\Delta(d-1))\,2^{m(n-1)}.
\end{equation}
This is close to the total number $2^{mn}$ of points, so we need a more careful count. For $n\le3$ and large $d$, the term $2^{N_{d-2}}$ compensates for the error term $\Delta(d-1)$. For $n\ge4$, we also use that a point on two hypersurfaces is counted at least twice in $I$, but only once in $|\mathcal Z|$. Therefore, we look for many points that lie on at least two hypersurfaces from $\mathcal H$. The proof has five steps.
\begin{itemize}
\item[(i)] We choose two disjoint families $\mathcal F_x$ and $\mathcal F_y$ of polynomials of degree $d-1$ over $\F_2$.
\item[(ii)] For every $f\in\mathcal F_x$ and $h\in\mathcal F_y$, we show that the ideal $(f,h)$ is prime over $\overline{\F}_2$. Thus, $f$ and $h$ cut out an absolutely irreducible variety of dimension $n-2$.
\item[(iii)] We deduce that both families are contained in $\mathcal H$, and that no third member of the families vanishes on the whole common zero set of $f$ and $h$.
\item[(iv)] We count the common zeros of each pair $(f,h)$, and discard the few that lie on a third member. The remaining sets for different pairs are disjoint, and all their points lie on at least two hypersurfaces from $\mathcal H$. This gives a lower bound for $I-|\mathcal Z|$.
\item[(v)] We combine this bound with the estimates of Section~\ref{sec:orbit}, and show that $|\mathcal E|<2^{mn}$ for all but $21$ pairs $(n,d)$. We treat these pairs in Appendix~\ref{sec:table}.
\end{itemize}
We carry out steps (i)--(iv) in the next subsection, and step (v) in the last two subsections.

\subsection*{Counting points on more than one hypersurface}
The following lemma is the result of steps (i)--(iv). Points on several hypersurfaces are also used over $\F_2$ in \cite[Lemma~6.7 and Theorem~6.8]{ALY}.

\begin{lemma}\label{lem:pairs}
Let $C=\binom{d+1}{2}$. If $n\ge4$ and $m\ge36$, then
\begin{equation}\label{eq:twice}
I-|\mathcal Z|\ge2^{mn-2C-5}.
\end{equation}
\end{lemma}

\begin{proof}
We write the variables as $x,y,z_1,\ldots,z_{n-2}$, and let 
\begin{equation}
\label{eq:z}
\boldsymbol{z} \colonequals (z_1,\ldots,z_{n-2}).
\end{equation}

Let $\mathcal F_x$ and $\mathcal F_y$ be the families of polynomials of degree at most $d-1$ over $\F_2$ given by
\[
\begin{array}{c|c|cc}
&\text{restriction to }\boldsymbol{z}=0&
\text{coefficient of } z_1&\text{coefficient of } z_2\\ \hline
f\in\mathcal F_x&x^{d-1}&1&0\\
h\in\mathcal F_y&y^{d-1}&0&1
\end{array}
\]
These conditions fix $C+2$ of the $m$ coefficients, namely those of the $C$ monomials in $x,y$ and those of $z_1$ and $z_2$. The number of elements in each family is
\begin{equation}\label{eq:D}
D=2^{m-C-2}.
\end{equation}

Now fix $f\in\mathcal F_x$ and $h\in\mathcal F_y$. Let $X\subset\mathbb A^n$ be the affine scheme over $\overline{\F}_2$ defined by $f=h=0$, and consider the projection $\pi\colon X\to\mathbb A^{n-2}$ given by $(x,y,\boldsymbol{z})\mapsto\boldsymbol{z}$; see \eqref{eq:z}. For $\boldsymbol{z}=0$, the equations $f=h=0$ become $x^{d-1}=y^{d-1}=0$. Thus, the fiber of $\pi$ over $\boldsymbol{z}=0$ is a zero-dimensional scheme whose only point is the origin, and its coordinate ring is
\begin{equation}\label{eq:fiber}
\overline{\F}_2[x,y]/(x^{d-1},y^{d-1}).
\end{equation}
We will see that the origin is a smooth point of $X$, and that it lies on every irreducible component of $X$. It will follow that $X$ is irreducible. More precisely, we show the following.

\begin{claim}
\label{lem:prime} 
The ideal $(f,h)$ is prime in $\overline{\F}_2[x,y,z_1,\ldots,z_{n-2}]$.
\end{claim}

\begin{proof}[Proof of Claim~\ref{lem:prime}.]
We let $R\colonequals \overline{\F}_2[z_1,\ldots,z_{n-2}]$ and
\begin{equation}
\label{eq:LL}
\Lambda \colonequals R[x,y]/(f,h),
\end{equation}
which is the coordinate ring of $X$. We will show that $\Lambda$ is a domain. First, comparing monomials by their total degree in $x,y$, we observe that the leading monomials of $f$ and $h$ are $x^{d-1}$ and $y^{d-1}$, since all their other monomials are divisible by some $z_i$. As $x^{d-1}$ and $y^{d-1}$ are coprime, $f,h$ form a Gr\"obner basis. Thus, $\Lambda$ is free over $R$ with basis $x^iy^j$ for $0\le i,j<d-1$, and has dimension $n-2$.

At the origin, the gradients of $f$ and $h$ are linearly independent, by the prescribed coefficients of $z_1$ and $z_2$. Hence, the local ring of $\Lambda$ at the origin is regular, and thus a domain. It remains to show that $\Lambda$ embeds in this local ring. Let $b\in\Lambda$ be nonzero at the origin. Then $b$ is a unit in the ring \eqref{eq:fiber}, so multiplication by $b$ on the free $R$-module $\Lambda$ is invertible modulo $(z_1,\ldots,z_{n-2})$. Thus, its determinant is nonzero in $R$, and multiplication by $b$ is injective.

This concludes our proof of Claim~\ref{lem:prime}.
\end{proof}

Since the $x^iy^j$ form a basis of $\Lambda$ (see \eqref{eq:LL}), it follows that
\begin{equation}\label{eq:lowdeg}
\text{no nonzero polynomial of degree less than $d-1$ in $x,y$ lies in $(f,h)$.}
\end{equation}
The polynomials $f$ and $h$ are absolutely irreducible, since a proper factorization would have a factor of total degree less than $d-1$ in this prime ideal, contradicting \eqref{eq:lowdeg}. Thus, both families are contained in $\mathcal H$. Moreover, no third member $g$ of $\mathcal F_x\cup\mathcal F_y$ vanishes on the whole common zero set of $f$ and $h$. Indeed, $g-f$ or $g-h$, according to the family of $g$, is a nonzero polynomial of degree less than $d-1$ in $x,y$, so $g\notin(f,h)$ by \eqref{eq:lowdeg}.

We now count the common zeros of $f$ and $h$. By Claim~\ref{lem:prime}, the common zero set is an absolutely irreducible variety of dimension $n-2$. Its degree is at most $(d-1)^2$ by B\'ezout's inequality, and its intersection with a third member has dimension at most $n-3$ and degree at most $(d-1)^3$. The estimates of Section~\ref{sec:orbit} require that $2^m>2(n-1)(d-1)^4$, which holds since $n-1\le m$, $(d-1)^2\le2m$ and $8m^3<2^m$. As $m\ge36$, we also have (see equation~\eqref{eq:delta})
\[
\Delta((d-1)^2)\le(2m)^2\,2^{-m/2}+5(2m)^5\,2^{-m}<\frac14.
\]
Hence, for each pair $(f,h)$ and third member $g$, the numbers of zeros in $\F_{2^m}^n$ satisfy
\begin{equation}\label{eq:pair}
\#\{f=h=0\}\ge\frac34\cdot2^{m(n-2)}\qquad\text{and}\qquad\#\{f=h=g=0\}\le(d-1)^3\,2^{m(n-3)}.
\end{equation}

For each of the $D^2$ pairs, we discard the common zeros that lie on a third member, for which there are fewer than $2D$ choices. The remaining sets for different pairs are disjoint, and each of their points is counted at least twice in $I$, but only once in $|\mathcal Z|$. Therefore, by \eqref{eq:pair},
\[
I-|\mathcal Z|\ge D^2\left(\frac34\cdot2^{m(n-2)}-2D(d-1)^3\,2^{m(n-3)}\right)
\ge \frac{D^2}{2}\cdot2^{m(n-2)}=2^{mn-2C-5},
\]
where we used \eqref{eq:D}, and that $D(d-1)^3/2^m=(d-1)^3/2^{C+2}\le 1/32$ for $d\ge3$.

This concludes our proof of Lemma~\ref{lem:pairs}.
\end{proof}

\subsection*{Reduction to finitely many cases}
We now carry out step (v) for $m\ge36$. The idea is to bound the number of points outside $\mathcal E$ from below by $2^{m(n-1)}$ times the difference between a main term and two error terms.
\begin{itemize}
\item The main term is $2^\xi$, with $\xi$ defined in \eqref{eq:exponents}. For $n\le3$, it comes from the term $2^{N_{d-2}}$ in \eqref{eq:incTwo}. For $n\ge4$, it comes from Lemma~\ref{lem:pairs}.
\item The first error term comes from $\Delta(d-1)$ in \eqref{eq:incTwo}. It is at most $2(d-1)^2\,2^{m/2}$.
\item The second error term comes from the points of $\mathcal E\setminus\mathcal Z$. It is at most $(d-1)^2\,2^\tau$, with $\tau$ defined in \eqref{eq:exponents}.
\end{itemize}
For this difference to be positive, we need $\xi$ to be larger than both $m/2$ and $\tau$, with enough room for the factors $(d-1)^2$. The precise condition is \eqref{eq:criterion} below. When $n$ or $d$ is large, $\xi$ is much larger than $m/2$ and $\tau$, so only finitely many pairs $(n,d)$ remain.

With $C$ as in Lemma~\ref{lem:pairs}, we set
\begin{equation}\label{eq:exponents}
\xi=\begin{cases}
N_{d-2}&\text{if }n\le3,\\
m-2C-5&\text{if }n\ge4,
\end{cases}
\qquad
\tau=\begin{cases}
3(n+1)&\text{if }d=3,\\
2N_{d/2}&\text{if }d\ge4.
\end{cases}
\end{equation}

We first bound the number of points outside $\mathcal Z$. As in the proof of Proposition~\ref{prop:large}, we have
\begin{equation}\label{eq:DeltaTwo}
\Delta(d-1)\le2(d-1)^2\,2^{-m/2},
\end{equation}
since $5(2m)^{7/6}\le2^{m/2}$ for $m\ge36$. Using \eqref{eq:incTwo} for $n\le3$, and also \eqref{eq:twice} for $n\ge4$, we obtain
\begin{equation}\label{eq:outsideZ}
2^{mn}-|\mathcal Z|\ge2^{m(n-1)}\bigl(2^{\xi}-2^m\Delta(d-1)\bigr)\ge 2^{m(n-1)}\bigl(2^{\xi}-2(d-1)^2\,2^{m/2}\bigr),
\end{equation}
where the second inequality follows from \eqref{eq:DeltaTwo}.

For the points of $\mathcal E\setminus\mathcal Z$, we bound the sum in \eqref{eq:extra}. First, we have
\begin{equation}\label{eq:sN}
sN_{h_s}\le\tau\quad\text{for every }s\in\mathcal S,
\end{equation}
by Lemma~\ref{lem:arith} if $d\ge4$, and because $s\le3$ and $h_s=1$ if $d=3$. Moreover, since $2^s-1\ge\frac34\cdot2^s$ for $s\ge2$, we have
\begin{equation}\label{eq:geometric}
\sum_{s\ge2}\frac1{2^s-1}\le\frac43\sum_{s\ge2}\frac1{2^s}=\frac23.
\end{equation}
As $h_s\le d/2$, combining \eqref{eq:extra}, \eqref{eq:sN} and \eqref{eq:geometric} gives
\begin{equation}\label{eq:extraTwo}
|\mathcal E|-|\mathcal Z|\le2^{m(n-1)}\cdot\frac d2\cdot\frac23\cdot2^\tau\le2^{m(n-1)}(d-1)^2\,2^\tau.
\end{equation}

To combine these bounds, let $M=\max\{m/2,\tau\}$. Subtracting \eqref{eq:extraTwo} from \eqref{eq:outsideZ}, we obtain
\begin{equation}\label{eq:lower}
\bigl|\F_{2^m}^n\setminus\mathcal E\bigr|
\ge 2^{m(n-1)}\bigl(2^{\xi}-3(d-1)^2\,2^M\bigr).
\end{equation}
The right-hand side is positive if
\begin{equation}\label{eq:criterion}
2^{\xi-M}>3(d-1)^2.
\end{equation}

\subsection*{Checking the condition in each range}
We check \eqref{eq:criterion} in the following ranges, all of which satisfy $m\ge36$. The table gives a lower bound for $\xi-M$ in each range, which we prove below. In every case, this bound is large enough for \eqref{eq:criterion}.
\begin{center}
\begin{tabular}{l|c}
Range & Lower bound for $\xi-M$\\ \hline
$n=2$, $d\ge12$ & $d-2$\\
$n=3$, $d\ge8$ & $d$\\
$n\ge4$, $d\ge6$ & $d+1$\\
$d=3$, $n\ge9$ & $8$\\
$d=4$, $n\ge7$ & $23$\\
$d=5$, $n\ge5$ & $20$
\end{tabular}
\end{center}

\smallskip
\noindent\textbf{Case 1:} $n=2$, $d\ge12$; or $n=3$, $d\ge8$.

Here, we have $\xi=N_{d-2}$ and $\tau=2N_{d/2}$. For $n=2$,
\[
N_{d-2}-\frac m2=\frac{d(d-3)}4,\qquad N_{d-2}-\tau=\frac{d^2-8d-8}4.
\]
Both are at least $d-2$ for $d\ge12$, so $\xi-M\ge d-2$, and $2^{d-2}>3(d-1)^2$. For $n=3$,
\[
N_{d-2}-\frac m2=\frac{d(d+1)(d-4)}{12},\qquad
N_{d-2}-\tau=\frac{4(d-1)d(d+1)-(d+2)(d+4)(d+6)}{24}.
\]
Both are at least $d$ for $d\ge8$, so $\xi-M\ge d$, and $2^d>3(d-1)^2$.

\smallskip
\noindent\textbf{Case 2:} $n\ge4$, $d\ge6$.

Here, we use the ratios
\begin{equation}\label{eq:ratios}
\frac\tau m=2\prod_{i=1}^n\frac{d/2+i}{d-1+i}\qquad\text{and}\qquad\frac mC=\prod_{i=3}^n\frac{d-1+i}{i}.
\end{equation}
The first one decreases in both $n$ and $d$, while the second one increases in both. At $(n,d)=(4,6)$, they are equal to $5/9$ and $6$. Hence, $M\le5m/9$ and $m\ge6C$, so
\[
\xi-M\ge\frac{4m}9-2C-5\ge\frac{2C}3-5\ge d+1,\qquad\text{and}\qquad2^{d+1}>3(d-1)^2.
\]

\smallskip
\noindent\textbf{Case 3:} $d=3$, $n\ge9$; $d=4$, $n\ge7$; or $d=5$, $n\ge5$.

For fixed $d$, the ratio $\tau/m$ decreases as $n$ increases. This follows from \eqref{eq:ratios} if $d\ge4$, and for $d=3$, the ratio equals $6/(n+2)$. Hence, $m-M=\min\{m/2,m-\tau\}$ increases with $n$ once $\tau\le m$, and so does $\xi-M=m-M-2C-5$. We have $\tau\le m$ and $\xi-M\ge8,23,20$ at $(n,d)=(9,3),(7,4),(5,5)$, while $3(d-1)^2\le48<2^8$.

\begin{proof}[Proof of Proposition~\ref{prop:two}]
In the ranges above, \eqref{eq:criterion} holds, so \eqref{eq:lower} gives a point $a\in\F_{2^m}^n\setminus\mathcal E$, and $P=(1:a)$ has the desired property by Lemma~\ref{lem:tests}. These ranges leave the $21$ pairs $(n,d)$ listed in Appendix~\ref{sec:table}, where we give, for each of them, a point that passes the tests of Lemma~\ref{lem:tests}.
\end{proof}

\appendix

\section{Explicit points over \texorpdfstring{$\F_2$}{F\_2}}\label{sec:table}

For each of the $21$ pairs $(n,d)$ not covered by the estimates of
Section~\ref{sec:two}, we give a point passing the tests of
Lemma~\ref{lem:tests}. Write $c=\sum_i c_i2^i$ in binary and let
$\alpha$ be a root of $f(T)=T^m+\sum_i c_iT^i$ over $\F_2$. The entry
$(c,b)$ represents the point
\[
P=(1:\alpha:\alpha^b:\alpha^{b^2}:\cdots:\alpha^{b^{n-1}}).
\]
Within a row, the entries are in increasing order of $n$.
\[
\begin{array}{c|c|l}
d& n &(c,b)\\ \hline
3&3,\ldots,8&(9,9),\ (3,10),\ (5,8),\ (3,9),\ (53,4),\ (27,3)\\
4&3,\ldots,6&(9,11),\ (5,13),\ (149,14),\ (33,7)\\
5&2,3,4&(3,36),\ (5,13),\ (43,7)\\
6&2,3&(5,25),\ (149,10)\\
7&2,3&(3,39),\ (33,24)\\
8&2&(53,21)\\
9&2&(27,32)\\
10&2&(71,31)\\
11&2&(23,48)
\end{array}
\]

\subsection*{Verification}
For each entry, the polynomial $f$ is irreducible, since $\gcd(f,T^{2^i}-T)=1$ for $1\le i\le m/2$. By definition, $P$ passes the test $(s,j)$ if and only if the values at $P$ of the monomials of degree $j$ are linearly independent over $\F_{2^s}$. We checked this for all $39$ required tests by computing modulo $f$.

The Python script \texttt{verify\_appendix\_A.py}, which verifies all $21$
entries in the table, is available on the first author's GitHub page at the following link.
\begin{center}
\url{https://sasgarli.github.io/geometric-irreducibility/}
\end{center}

\end{document}